\documentclass[11pt]{article}
\usepackage[T1]{fontenc}
\usepackage[utf8]{inputenc}
\usepackage{lmodern}
\usepackage[letterpaper,margin=1in]{geometry}
\usepackage{amsmath,amssymb,amsthm}
\usepackage[hidelinks]{hyperref}
\newtheorem{theorem}{Theorem}
\newtheorem{lemma}{Lemma}
\newtheorem{corollary}{Corollary}
\theoremstyle{definition}
\newtheorem{definition}{Definition}
\newcommand{\STS}{\operatorname{STS}}
\newcommand{\VTS}{\operatorname{VTS}}

\newcommand{\lc}{\underline{\chi}}
\newcommand{\uc}{\overline{\chi}}
\newcommand{\B}{\mathcal B}
\newcommand{\F}{\mathcal F}
\hypersetup{pdftitle={On the Chromatic Spectrum and the Difference Between the Chromatic Numbers of Voloshin Triple Systems},pdfauthor={Mario Gionfriddo and Vitaly I. Voloshin}}
\title{On the Chromatic Spectrum and the Difference Between the Chromatic Numbers of Voloshin Triple Systems}
\author{Mario Gionfriddo\\[3pt]
\small Department of Mathematics and Computer Science\\
\small University of Catania, 95125 Catania, Italy\\
\small \href{mailto:gionfriddo@dmi.unict.it}{\texttt{gionfriddo@dmi.unict.it}}\\[8pt]
\normalsize Vitaly I. Voloshin\\[3pt]
\small Professor Emeritus of Mathematics\\
\small Troy University, Troy, Alabama, USA\\
\small \href{mailto:vvoloshin@troy.edu}{\texttt{vvoloshin@troy.edu}}}
\date{25 December 2026}
\begin{document}
\maketitle
\begin{abstract}
The paper establishes general structural results on gap-free chromatic spectra and proves that the difference between the upper and lower chromatic numbers of Voloshin triple systems is unbounded. We first obtain two inclusions relating the feasible sets of a bicolourable Steiner triple system and an arbitrary doubling-plus-one extension. These inclusions imply that doubling preserves gap-free spectra and, in particular, that every system obtained by repeated doubling from the Fano plane has a gap-free spectrum. Next, using direct products of Steiner loops, we show that the feasible set of a fixed product system contains the sumset of the feasible sets of its factors. Consequently, for every positive integer $d$, there exists a system of order $40^d-1$ admitting every number of colours from $3d$ to $5d$. The original dichotomy for recursively doubled systems is resolved using a recent construction of Caleshu, with feasible set $\{10,11\}$ at order $2047$. Combining that construction with our product and preservation theorems, we prove that for every $h\geq11$ there exists a recursively doubled system of order $2^h-1$ with upper chromatic number $h$, lower chromatic number at most $h-\lfloor h/11\rfloor$, and a gap-free spectrum. Finally, we independently verify Graham's computer-assisted counterexample of order $39$, with feasible set $\{3,5\}$, by two exhaustive backtracking procedures. This refutes the general gap-free conjecture without contradicting the preservation theorem for recursively doubled systems.
\end{abstract}

\section{Introduction}
In mixed hypergraph colouring~\cite{voloshin}, a $\mathcal C$-edge must contain two vertices of the same colour and a $\mathcal D$-edge two vertices of different colours. If each block of a Steiner triple system (STS) is both a $\mathcal C$-edge and a $\mathcal D$-edge, each block must contain exactly two colours. The resulting mixed hypergraphs are called Bi-Steiner Triple Systems (BSTSs). Gionfriddo~\cite{gion2026} introduced the term Voloshin Triple System (VTS) for an STS equipped with such a colouring.

The feasible sets of general mixed hypergraphs were characterized by Jiang, Mubayi, Tuza, Voloshin and West~\cite{jiang2002}; in particular, arbitrary nonempty finite sets of integers greater than one are realizable. Related characterizations for uniform and bi-uniform mixed hypergraphs were obtained by Bujtás and Tuza~\cite{bujtas2008} and Axenovich, Cherubini and Ueckerdt~\cite{axenovich2016}. The study of one-realizations, in which every feasible colour count corresponds to exactly one colouring up to permutation of colours, was further developed in~\cite{zhao2016,zhao2018}. In contrast, we investigate restrictions imposed on chromatic spectra by the particular incidence structure of Steiner triple systems.

Bicolourings of STSs were investigated by Colbourn, Dinitz and Rosa~\cite{cdr}; see also the survey~\cite{survey} and the monograph~\cite{gmvbook}. Unlike ordinary graph colouring, the lower and upper chromatic numbers of a VTS need not coincide, and its feasible set need not \emph{a priori} be an interval. Two conjectures restated in~\cite{gion2026} concern, respectively, equality of the chromatic numbers for systems obtained by repeated doubling from $\STS(3)$, and the absence of gaps in the spectra of all VTSs~\cite{gion2003}. Previous work on these problems includes~\cite{buratti,milazzo,extending,bujtas,feasible}. In particular, the equality was proved for $h<10$ by Buratti, Gionfriddo, Milazzo and Voloshin~\cite{buratti}. A recent research note of Caleshu~\cite{caleshu} constructs recursively doubled systems admitting two distinct colour counts, thereby settling the equality conjecture negatively. Graham~\cite{graham} has also constructed a bicolourable $\STS(39)$ with a broken spectrum, settling the general gap-free conjecture negatively. Section 7 gives a separate computational verification of his example.

Our main structural contributions are threefold. First, a general preservation theorem for arbitrary doublings proves the gap-free property for the recursively doubled class, without assuming equality of its chromatic numbers. Second, a sumset inclusion for direct products of Steiner loops establishes superadditivity of the difference between the chromatic numbers and answers the question of its possible size raised in~\cite{extending}: this difference is unbounded. Third, closure of the recursively doubled class under these products originally gave a dichotomy: a single counterexample to equality would entail arbitrarily large differences in this class. Caleshu's counterexample now settles this dichotomy. Our product and doubling theorems further give a logarithmic lower bound for the maximum difference at \emph{every} recursively doubled order $2^h-1$ with $h\geq11$, while the spectrum of every system in this class remains gap-free. In addition, we give a reproducible computational confirmation of Graham's example and show why no counterexample at order $39$ can contain an $\STS(19)$ subsystem.

\section{Preliminaries}
An $\STS(v)$ is a pair $(X,\B)$ with $|X|=v$, where $\B$ is a family of triples and every pair of distinct vertices of $X$ is contained in exactly one block.

\begin{definition}[Following~\cite{gion2026}]
A Voloshin triple system $\VTS(v)$ is a triple $\Sigma=(X,\B,\varphi)$, where $(X,\B)$ is an $\STS(v)$ and $\varphi:X\to K$ is a colouring satisfying
\[
 |\{\varphi(x):x\in B\}|=2\qquad (B\in\B).
\]
\end{definition}
Such a colouring is called admissible (or a bicolouring), and it is strict if every colour is used. Although a VTS has a specified colouring, its chromatic invariants refer to all admissible colourings of the underlying BSTS $(X,\B,\B)$. Write $r_k(\Sigma)$ for the number of strict $k$-colourings, up to permutation of colours. Its chromatic spectrum is $(r_1,\ldots,r_v)$, and its feasible set is
\[
 \Omega(\Sigma)=\{k:r_k(\Sigma)>0\}.
\]
The lower and upper chromatic numbers are $\lc=\min\Omega$ and $\uc=\max\Omega$, respectively. Put $\delta(\Sigma)=\uc(\Sigma)-\lc(\Sigma)$. The spectrum is gap-free if $\Omega(\Sigma)=\{\lc,\lc+1,\ldots,\uc\}$; otherwise it is broken. The feasible set of an individual system must not be confused with the order-wise set of possible colour counts~\cite{cdr}.

\paragraph{Doubling-plus-one.}
For an initial VTS $\Sigma=(X,\B,\varphi)$ of order $v$, take a disjoint set $Y$ of $v+1$ vertices and a 1-factorization $\F=\{F_x:x\in X\}$ of the complete graph on $Y$. Define
\[
 X'=X\cup Y,\qquad
 \B'=\B\cup\bigl\{\{x,y,z\}:x\in X,\ \{y,z\}\in F_x\bigr\}.
\]
This is an $\STS(2v+1)$. Extending $\varphi$ by one common new colour on $Y$ gives a VTS $\Sigma'$.

\begin{definition}
A VTS is \emph{recursively doubled} if its underlying STS is obtained from $\STS(3)$ by a finite sequence of doubling-plus-one constructions. For order at least seven, one may equivalently start from the Fano plane $\STS(7)$.
\end{definition}
Thus recursive doubling defines a subclass of VTSs, not an additional requirement in Definition~1.

\section{The preservation theorem}
For a set of integers $A$, write $A+1=\{a+1:a\in A\}$.

\begin{theorem}\label{thm:inclusion}
Let $\Sigma'$ be obtained from a VTS $\Sigma$ by an arbitrary doubling-plus-one construction. Then
\begin{equation}\label{eq:inclusion}
 \Omega(\Sigma)+1\subseteq\Omega(\Sigma')
 \subseteq\Omega(\Sigma)\cup(\Omega(\Sigma)+1).
\end{equation}
\end{theorem}
\begin{proof}
Every strict $k$-colouring of $X$ extends to a strict $(k+1)$-colouring of $X'$ by giving all vertices of $Y$ one common new colour (see also~\cite{extending}). Each new block has two vertices of $Y$ and one of $X$; hence it has exactly two colours. This proves the first inclusion.

Conversely, take a strict $k$-colouring of $X'$. Its restriction to the subsystem on $X$ is admissible. If two different colours absent from $X$ occur on vertices $y,z\in Y$, then the unique factor $F_x$ containing $\{y,z\}$ gives a block $\{x,y,z\}$ with three distinct colours, a contradiction. Thus at most one of the $k$ colours is absent from $X$. The restriction is strict with either $k$ or $k-1$ colours, proving the second inclusion.
\end{proof}

\begin{theorem}\label{thm:preserve}
The doubling-plus-one construction preserves gap-free chromatic spectra of Voloshin triple systems.
\end{theorem}
\begin{proof}
If $\Omega(\Sigma)=\{a,\ldots,b\}$, Theorem~\ref{thm:inclusion} gives
\[
 \{a+1,\ldots,b+1\}\subseteq\Omega(\Sigma')
 \subseteq\{a,\ldots,b+1\}.
\]
Thus $\Omega(\Sigma')$ is either $\{a,\ldots,b+1\}$ or $\{a+1,\ldots,b+1\}$.
\end{proof}

\begin{theorem}\label{thm:recursive}
Every VTS obtained from $\VTS(3)$, or from the Fano plane $\VTS(7)$, by repeated doubling-plus-one constructions has a gap-free chromatic spectrum.
\end{theorem}
\begin{proof}
The initial system $\VTS(3)$ has feasible set $\{2\}$. Apply Theorem~\ref{thm:preserve} inductively. The Fano plane is the unique STS of order seven and is a doubling of $\STS(3)$.
\end{proof}

\begin{theorem}\label{thm:numbers}
Under arbitrary doubling,
\begin{align*}
 \uc(\Sigma')&=\uc(\Sigma)+1,\\
 \lc(\Sigma)&\leq\lc(\Sigma')\leq\lc(\Sigma)+1.
\end{align*}
In particular, $\delta(\Sigma')-\delta(\Sigma)\in\{0,1\}$.
\end{theorem}
\begin{proof}
Take maxima and minima in~\eqref{eq:inclusion} and subtract.
\end{proof}

\begin{corollary}\label{cor:recursive}
Every recursively doubled VTS $\Sigma_h$ of order $2^h-1$ has
\[
 \Omega(\Sigma_h)=\{\lc(\Sigma_h),\ldots,h\}.
\]
Moreover, if $\delta(\Sigma_h)>0$, then every subsequent doubling also has positive difference.
\end{corollary}
\begin{proof}
From $\uc(\VTS(3))=2$, Theorem~\ref{thm:numbers} gives $\uc(\Sigma_h)=h$ and monotonicity of $\delta$; Theorem~\ref{thm:recursive} gives the interval property.
\end{proof}
For this class the value of the upper chromatic number was known~\cite{milazzo,buratti,gion2026}. The additional conclusion is that every intermediate number of colours is feasible, whether or not the chromatic numbers coincide. At order 15, the survey~\cite{survey} credits Rosa with the characterization of bicolourable STSs as precisely those containing an STS(7) subsystem.

We record a standard converse to the doubling construction, also needed for the product argument.

\begin{lemma}\label{lem:subsystem}
An $\STS(2v+1)$ containing a subsystem $\STS(v)$ is a doubling of that subsystem.
\end{lemma}
\begin{proof}
Let $X$ be the subsystem and $Y$ its complement. Every block through $x\in X$ and $y\in Y$ has its third vertex in $Y$: a pair of vertices of $X$ is already covered inside $X$. For each $x$, these blocks pair up the vertices of $Y$ in a perfect matching $F_x$. Distinct $x$ give edge-disjoint matchings, since every pair of $Y$ occurs in only one block. The $v$ matchings contain $v(v+1)/2=\binom{v+1}{2}$ edges in total and therefore form a 1-factorization of the complete graph on $Y$. All pairs in $Y$ are covered, so no additional blocks lie entirely in $Y$.
\end{proof}

\section{The direct-product theorem}
Multiplication constructions for bicolourable STSs are studied in~\cite{cdr,dinitzstinson}. Here we use the ordinary direct product of Steiner loops and track the feasible set of a \emph{fixed} product system.

Given an STS $(X,\B)$, adjoin an identity $0$ and form the Steiner loop $L=X\cup\{0\}$, with multiplication $0\cdot x=x\cdot 0=x$, $x\cdot x=0$, and $x\cdot y=z$ whenever $\{x,y,z\}\in\B$. It is commutative and satisfies $x\cdot(x\cdot y)=y$. Conversely, these identities define an STS on the nonidentity elements of such a loop through the blocks $\{x,y,x\cdot y\}$ for distinct nonzero $x,y$.

For the loops $L_1,L_2$ associated with VTSs $\Sigma_1,\Sigma_2$, the coordinatewise product $L_1\times L_2$ satisfies these identities. Denote the resulting STS on $(L_1\times L_2)\setminus\{(0,0)\}$ by $\Sigma_1\star\Sigma_2$, equipped with an admissible colouring furnished by the next theorem. Its order is
\begin{equation}\label{eq:prodorder}
 v(\Sigma_1\star\Sigma_2)=(v_1+1)(v_2+1)-1.
\end{equation}
For subsets $A,B$ of the integers, their sumset is $A+B=\{a+b:a\in A,\ b\in B\}$.

\begin{theorem}[Sumset inclusion]\label{thm:sumset}
For any two VTSs $\Sigma_1,\Sigma_2$, their product is bicolourable and
\begin{equation}\label{eq:sumset}
 \boxed{\Omega(\Sigma_1)+\Omega(\Sigma_2)
 \subseteq\Omega(\Sigma_1\star\Sigma_2).}
\end{equation}
In particular,
\begin{align*}
 \lc(\Sigma_1\star\Sigma_2)&\leq\lc(\Sigma_1)+\lc(\Sigma_2),\\
 \uc(\Sigma_1\star\Sigma_2)&\geq\uc(\Sigma_1)+\uc(\Sigma_2),\\
 \delta(\Sigma_1\star\Sigma_2)&\geq\delta(\Sigma_1)+\delta(\Sigma_2).
\end{align*}
\end{theorem}
\begin{proof}
Let $X_i=L_i\setminus\{0\}$ for $i=1,2$, and let
$k_1\in\Omega(\Sigma_1)$ and $k_2\in\Omega(\Sigma_2)$ be arbitrary. Choose strict colourings
\[
 f_1:X_1\longrightarrow\{1,\ldots,k_1\},\qquad
 f_2:X_2\longrightarrow\{k_1+1,\ldots,k_1+k_2\}.
\]
In particular, their palettes are disjoint.

\emph{Construction of the colouring.}
For each vertex $(x,y)$ of the product, put
\begin{equation}\label{eq:colouring}
 f(x,y)=
 \begin{cases}
 f_1(x),& x\ne0,\\
 f_2(y),& x=0.
 \end{cases}
\end{equation}
The second case necessarily has $y\ne0$. If $A_1,\ldots,A_{k_1}$ and $B_1,\ldots,B_{k_2}$ are the nonempty colour classes of the two factor colourings, the product classes are precisely
\[
 A_i\times L_2\quad(1\leq i\leq k_1),\qquad
 \{0\}\times B_j\quad(1\leq j\leq k_2).
\]
They are mutually disjoint and nonempty and partition the vertex set. Their sizes are $(v_2+1)|A_i|$ and $|B_j|$, respectively. Thus the proposed colouring uses exactly $k_1+k_2$ colours.

\emph{Verification on all blocks.}
Consider two distinct nonidentity elements $u=(x,y)$ and $w=(x',y')$ in the product loop. Its block through them is
\[
 \{(x,y),\ (x',y'),\ (x\cdot x',y\cdot y')\}.
\]
These are distinct nonidentity elements: indeed $u\cdot w=(0,0)$ would imply $w=u$ by the inverse identity, and $u\cdot w=u$ (respectively $w$) would imply $w=(0,0)$ (respectively $u=(0,0)$). Every block is of this form. Examine its first coordinates.

\smallskip
\noindent\emph{Case 1: $x,x'$ are distinct and nonzero.}
Then $x\cdot x'$ is nonzero and distinct from both, and $\{x,x',x\cdot x'\}$ is a block in $\Sigma_1$. By~\eqref{eq:colouring} the colours of the product block are $f_1(x),f_1(x'),f_1(x\cdot x')$. Admissibility of $f_1$ gives exactly two distinct colours.

\smallskip
\noindent\emph{Case 2: $x=x'\ne0$.}
Now $x\cdot x'=0$. Since $u\ne w$, we have $y\ne y'$, and $y\cdot y'\ne0$ (otherwise the inverse identity gives $y=y'$). The first two product vertices both have colour $f_1(x)$; the third has colour $f_2(y\cdot y')$. The disjoint palettes guarantee these two colours are different.

\smallskip
\noindent\emph{Case 3: exactly one of $x,x'$ is zero.}
By symmetry take $x\ne0$ and $x'=0$. Then $y'\ne0$ and $x\cdot 0=x$, so the three vertices receive colours $f_1(x),f_2(y'),f_1(x)$, comprising exactly two different colours.

\smallskip
\noindent\emph{Case 4: $x=x'=0$.}
Here $y,y'$ are distinct nonzero elements of $L_2$ and $\{y,y',y\cdot y'\}$ is a block in $\Sigma_2$. The three product vertices are assigned their colours by $f_2$, and again exactly two colours occur.

These four exhaustive cases show that each block contains exactly two colours. Hence $f$ is a strict admissible $(k_1+k_2)$-colouring. Crucially, the product STS depends only on the two underlying Steiner loops, not on the chosen values $k_1,k_2$ or on the particular factor colourings. All sums in~\eqref{eq:sumset} therefore belong to the feasible set of one and the same product system.

Taking $k_i=\lc(\Sigma_i)$ and then $k_i=\uc(\Sigma_i)$ proves the bounds on the lower and upper chromatic numbers, respectively. Combining these bounds gives
\[
 \delta(\Sigma_1\star\Sigma_2)
 \geq(\uc(\Sigma_1)+\uc(\Sigma_2))
       -(\lc(\Sigma_1)+\lc(\Sigma_2))
 =\delta(\Sigma_1)+\delta(\Sigma_2).
\]
\end{proof}

\begin{corollary}\label{cor:powers}
The $d$-fold product $\Sigma^{\star d}$ of a VTS of order $v$ has order $(v+1)^d-1$ and satisfies
\[
 \delta(\Sigma^{\star d})\geq d\,\delta(\Sigma).
\]
If $\{a,\ldots,b\}\subseteq\Omega(\Sigma)$, then
\[
 \{da,da+1,\ldots,db\}\subseteq\Omega(\Sigma^{\star d}).
\]
\end{corollary}
\begin{proof}
Apply Theorem~\ref{thm:sumset} inductively, using the fact that a sum of integer intervals is an integer interval.
\end{proof}
Theorem~\ref{thm:sumset} asserts inclusion, not equality. The product may admit additional colour counts, and the guaranteed interval alone does not exclude gaps elsewhere in its spectrum.

\section{Unbounded differences of chromatic numbers}
The first example with different upper and lower chromatic numbers is an STS(19) with feasible set $\{3,4\}$~\cite{lofaro}. Its powers already show unboundedness by Corollary~\ref{cor:powers}. A stronger quantitative result follows from an STS(39) admitting three consecutive colour counts (Theorem 6 of~\cite{extending}; Theorem 3.7 of~\cite{feasible}).

\begin{theorem}\label{thm:unbounded}
For every positive integer $d$ there exists a VTS $T_d$ of order $40^d-1$ such that
\[
 \{3d,3d+1,\ldots,5d\}\subseteq\Omega(T_d).
\]
In particular,
\[
 \lc(T_d)\leq3d,\qquad \uc(T_d)\geq5d,
 \qquad\boxed{\delta(T_d)\geq2d}.
\]
Thus the difference between the upper and lower chromatic numbers of Voloshin triple systems is unbounded.
\end{theorem}
\begin{proof}
By Theorem 3.7 of~\cite{feasible}, there exists a VTS $T$ of order 39 with $\Omega(T)=\{3,4,5\}$. Set $T_d=T^{\star d}$. Corollary~\ref{cor:powers} gives the order, the interval inclusion and the desired inequality.
\end{proof}

This answers the question raised in~\cite{extending}. It also yields logarithmic growth of the maximal difference along infinitely many orders. Indeed, the logarithmic upper bound~\cite{milazzobound} (see also Theorem 1.1 of~\cite{feasible}) gives $\uc\leq\lfloor\log_2(v+1)\rfloor$. For $v\geq7$ one has $\lc\geq3$~\cite{cdr,feasible}. Writing $D(v)$ for the maximum difference over bicolourable STSs of order $v$ (when they exist), we obtain, at $v=40^d-1$,
\[
 \frac{2\log(v+1)}{\log40}\leq D(v)
 \leq\lfloor\log_2(v+1)\rfloor-3.
\]
Thus $D(v)=\Theta(\log v)$ along this sequence. We do not assert a matching lower bound for all admissible orders.

\section{Unbounded differences in recursively doubled systems}
\begin{lemma}\label{lem:closure}
The direct product of two recursively doubled VTSs is recursively doubled.
\end{lemma}
\begin{proof}
Suppose the orders are $2^h-1$ and $2^j-1$. Adjoining an identity to the nested STS subsystems gives subloop chains $(A_i)_{i=0}^h$ and $(B_i)_{i=0}^j$ of orders $2^i$ (including the identity subloop and a subloop of order two). In the product loop use the chain
\[
 A_0\times B_0\subset\cdots\subset A_h\times B_0
 \subset A_h\times B_1\subset\cdots\subset A_h\times B_j.
\]
Every term is a subloop, and consecutive orders differ by a factor of two. Beginning with the subloop of size four and removing the identity gives nested STS subsystems of orders $3,7,\ldots,2^{h+j}-1$. By Lemma~\ref{lem:subsystem} each step is a doubling.
\end{proof}

The product and preservation results yield the following implication, which was the basis of the dichotomy in the original version of this paper. If a recursively doubled system of order $2^h-1$ has lower chromatic number $a<h$, then its $m$-fold product is recursively doubled, has order $2^{mh}-1$, and has feasible set containing $\{ma,\ldots,mh\}$. Its chromatic spectrum is gap-free and its chromatic-number difference is at least $m(h-a)$. Thus a single counterexample to equality suffices for arbitrarily large differences.

\subsection{The counterexample of Caleshu}

Caleshu~\cite{caleshu}, in a research note dated 21 December 2026, gives a construction of recursively doubled $\STS(2^h-1)$ with feasible set $\{h-1,h\}$ for every $h\geq11$. For completeness, we record the essential combinatorial certificate and the argument realizing it; both the allocation criterion and the certificate below are due to Caleshu. This makes the existence input to our quantitative theorem independent of any exhaustive search.

\begin{lemma}[Caleshu~\cite{caleshu}]\label{lem:allocation}
Let $t$ be a positive even integer and $a_i,b_i$ be positive integers ($1\leq i\leq r$). Put $N=t\sum_i b_i$. Suppose an admissible colouring of an $\STS(N-1)$ has selected colour classes of sizes $ta_i$, with possibly other colour classes. If nonnegative integers $m_{ij}$ ($i\ne j$) satisfy
\begin{equation}\label{eq:allocation}
 m_{ij}+m_{ji}=b_i b_j,\qquad
 \sum_{j\ne i}m_{ij}=a_i b_i,\qquad
 m_{ij}\leq a_i b_j,
\end{equation}
then there is a doubling of this system admitting an extension of this colouring in which $tb_i$ new vertices receive the $i$th selected colour and no new vertex receives any other colour.
\end{lemma}
\begin{proof}
We give the weighted-graph realization of the allocation. Set $w_i=tb_i$ and initially represent each new colour class by one vertex of weight $w_i$. Label edges by the $N-1$ old vertices, counting loops twice in degrees.

For each selected colour $i$, distribute $t^2m_{ij}/2$ units, for each $j\ne i$, among the $ta_i$ labels $x$ of colour $i$. Write $q_{xj}$ for the number of these units assigned to $x$. A cyclic distribution across the labels, with the position carried from one column to the next, gives each label $w_i/2$ units in total. Indeed, the sum of all column totals is $(ta_i)w_i/2$ by~\eqref{eq:allocation}. The entries satisfy
\[
 0\leq q_{xj}\leq
 \left\lceil\frac{tm_{ij}}{2a_i}\right\rceil\leq w_j/2,
\]
since $w_j/2$ is integral. For label $x$ of colour $i$, insert $2q_{xj}$ edges between $i$ and $j$ and $(w_j-2q_{xj})/2$ loops at $j$, for each $j\ne i$. For each label of an unselected colour, insert $w_j/2$ loops at each $j$. Every label has degree $w_i$ at vertex $i$, for each $i$. By the pair-sum equation in~\eqref{eq:allocation}, there are $w_iw_j$ edges between groups $i,j$. The total degree at $i$ is $(N-1)w_i$; hence there are $\binom{w_i}{2}$ loops there.

To expand a weighted vertex $v$ of weight $w>1$, make a bipartite multigraph whose left vertices are the labels and whose right vertices are the current weighted vertices. For each incident edge-end at $v$, join its label to the opposite endpoint (a loop contributes two edge-ends, both with opposite endpoint $v$). Each left degree is $w$. On the right, vertex $u\ne v$ has degree $ww_u$, and $v$ has degree $w(w-1)$. Split each right vertex into copies of degree $w$ by partitioning its incident edges. The resulting bipartite graph is $w$-regular and therefore has a perfect matching by Hall's theorem.

Move the chosen edge-end of each label to a new vertex of weight one, and decrease the weight of $v$ by one. The matching moves precisely $w_u$ edge-ends with opposite endpoint $u\ne v$ and $w-1$ loop ends. Since at most one edge-end per label is moved, no loop has both ends moved. Consequently all multiplicities remain the products of the relevant weights for distinct vertices, with $\binom{w_v}{2}$ loops at a vertex of weight $w_v$; the degree for each label remains equal to the weight at each vertex. Repeating the operation produces the simple graph $K_N$, in which each label is a perfect matching. Assign each new vertex the colour of its original group. For an old vertex of selected colour $i$, its matching consists of cross-colour pairs incident with colour $i$ and same-colour pairs of colours other than $i$. An old vertex of an unselected colour has only same-colour pairs. In either case all the resulting triples contain exactly two colours. This proves the claim.
\end{proof}

Caleshu's explicit allocation is
\[
\begin{aligned}
(a_1,\ldots,a_6)&=(8,16,32,64,128,256),\\
(b_1,\ldots,b_6)&=(13,18,32,65,129,255),\\
M&=\begin{pmatrix}
0&78&0&13&13&0\\
156&0&96&18&18&0\\
416&480&0&96&32&0\\
832&1152&1984&0&192&0\\
1664&2304&4096&8193&0&255\\
3315&4590&8160&16575&32640&0
\end{pmatrix}.
\end{aligned}
\]
Direct calculation verifies~\eqref{eq:allocation}, and $\sum_i b_i=512$. For $h\geq11$ set $t=2^{h-10}$, so that $N=512t=2^{h-1}$. Use as the old subsystem the binary projective $\STS(2^{h-1}-1)$, whose points are the nonzero vectors of $\mathbb F_2^{h-1}$ and whose blocks are $\{u,v,u+v\}$. It is recursively doubled along a flag of coordinate subspaces. Colouring a point by its last nonzero coordinate gives class sizes $1,2,4,\ldots,2^{h-2}$, where the sizes are successive powers of two; its six largest classes have sizes $ta_i$. The other classes have total size $8t-1$. By Theorem 11 and Corollary 3 of~\cite{buratti}, the binary projective system has only the feasible colour count $h-1$. Lemma~\ref{lem:allocation} extends the displayed colouring without introducing a new colour. By Theorem~\ref{thm:inclusion}, the resulting recursively doubled system $Q_h$ has
\begin{equation}\label{eq:caleshu}
 \Omega(Q_h)=\{h-1,h\},\qquad \delta(Q_h)=1.
\end{equation}
In particular, $Q_{11}$ has order $2047$ and feasible set $\{10,11\}$. The ten colour-class sizes in its displayed $10$-colouring are
\[
1,2,4,8,42,68,128,258,514,1022.
\]
Caleshu's note also reports an exhaustive integer exclusion of a counterexample at order $1023$, which, together with the result for $h<10$ in~\cite{buratti}, would make $2047$ the smallest counterexample order in the recursively doubled class. The existence argument above is purely combinatorial; neither the following theorem nor its proof relies on the computational minimality claim.

\subsection{An unconditional quantitative result}

\begin{theorem}\label{thm:dichotomy}
For every integer $h\geq11$, there exists a recursively doubled VTS $\Sigma_h$ of order $2^h-1$ such that
\[
 \uc(\Sigma_h)=h,\qquad
 \lc(\Sigma_h)\leq h-\left\lfloor h/11\right\rfloor,
\]
and
\begin{equation}\label{eq:recbound}
 \boxed{\delta(\Sigma_h)\geq\left\lfloor h/11\right\rfloor.}
\end{equation}
Its entire feasible set is gap-free, and in particular contains every integer from $h-\lfloor h/11\rfloor$ through $h$.
\end{theorem}
\begin{proof}
Write $h=11m+r$ with $m=\lfloor h/11\rfloor\geq1$ and $0\leq r<11$. Let $Q=Q_{11}$ be Caleshu's example in~\eqref{eq:caleshu}. Its $m$-fold direct product $P_m=Q^{\star m}$ has order $2048^m-1=2^{11m}-1$ and is recursively doubled by Lemma~\ref{lem:closure}. By Corollaries~\ref{cor:powers} and~\ref{cor:recursive},
\[
 \{10m,10m+1,\ldots,11m\}\subseteq\Omega(P_m),
 \qquad \uc(P_m)=11m,\qquad \delta(P_m)\geq m.
\]
Apply $r$ arbitrary doubling-plus-one constructions to $P_m$. The resulting recursively doubled system $\Sigma_h$ has order $2^h-1$. At each step Theorem~\ref{thm:numbers} increases the upper chromatic number by one and cannot decrease the difference. Theorem~\ref{thm:recursive} ensures a gap-free spectrum. Hence $\uc(\Sigma_h)=11m+r=h$ and $\delta(\Sigma_h)\geq m$, proving the assertion.
\end{proof}

In particular, at order $2^{11m}-1$ there is a recursively doubled VTS admitting every colour count from $10m$ to $11m$. The inclusion is not asserted to be equality. Thus the second alternative of the original dichotomy holds: the difference between the chromatic numbers is unbounded even in the recursively doubled class, although no system in the class has a broken spectrum.

\begin{corollary}\label{cor:logrec}
Let $D_{\rm rec}(v)$ denote the maximum chromatic-number difference among recursively doubled VTSs of order $v=2^h-1$, $h\geq2$. Then
\[
 \left\lfloor h/11\right\rfloor\leq D_{\rm rec}(2^h-1)\leq h-9
 \quad (h\geq11).
\]
In particular,
\[
 D_{\rm rec}(v)=\Theta(\log v)
 \quad\text{along all orders }v=2^h-1,\ h\to\infty.
\]
\end{corollary}
\begin{proof}
The lower bound follows from Theorem~\ref{thm:dichotomy}. Every recursively doubled system of order $2^h-1$ with $h\geq11$ contains a recursively doubled subsystem of order $2^9-1$, whose lower chromatic number is $9$ by Theorem 8 of~\cite{buratti}. Restriction of a colouring gives $\lc\geq9$, while Corollary~\ref{cor:recursive} gives $\uc=h$. The upper bound follows, and both bounds are of order $\log v$.
\end{proof}

A singleton feasible set refers to the number of colours and does not imply unique colourability. Although the equality conjecture is resolved negatively, the gap-free assertion for all recursively doubled systems holds without exception.

\section{Graham's counterexample and further questions}

\subsection{Independent verification of the counterexample}
Graham~\cite{graham} constructed a Steiner triple system $S_{39}$ with feasible set $\{3,5\}$, answering negatively the general gap-free spectrum conjecture of Gionfriddo~\cite{gion2003,gion2026} and resolving the order-$39$ problem left open in~\cite{feasible}. Graham's proof uses the SAT solver CaDiCaL and a clausal unsatisfiability certificate checked by DRAT-trim and a separate program. The preprint discloses AI participation and does not report expert review. To confirm the result independently of that search and certificate, we report two direct exhaustive backtracking checks, implemented with AI assistance and based solely on the triples in Graham's Appendix A.

The design is defined on $V=\{0,1,\ldots,38\}$. Direct checks verify that its $247$ triples cover all $\binom{39}{2}=741$ pairs exactly once. They also verify the two partitions given by Graham, with respective class sizes
\[
 (10,12,17)\qquad\text{and}\qquad (1,2,4,16,16).
\]
Each triple meets exactly two classes in each partition. It remains to exclude every strict $4$-colouring.

\paragraph{Search and symmetry reduction.}
Let $D_x\subseteq\{1,2,3,4\}$ denote the current domain of colours for point $x$. The triple $\{0,1,2\}$ is a block of $S_{39}$. In any admissible colouring of this block exactly two vertices have one colour and the remaining vertex a different colour. Up to renaming colours, it suffices to consider three initial cases, indexed by the vertex $s\in\{0,1,2\}$ whose colour is the singleton on this triple:
\[
 D_s=\{1\},\quad
 D_x=\{2\}\ \ (x\in\{0,1,2\}\setminus\{s\}),
 \quad D_x=\{1,2,3,4\}\ \ (x\notin\{0,1,2\}).
\]
Every strict $4$-colouring can be renamed to satisfy one of these cases, irrespective of its class sizes.

In each case, apply one of the two propagation rules below repeatedly until no domain changes. If any domain is empty, discard the branch. Otherwise, if some domain has size exceeding one, choose a vertex whose domain has minimum size among such domains, breaking ties by the vertex index, and branch once for each colour in that domain. If all domains are singletons, check every block directly and count the number of distinct colours. A leaf with fewer than four colours is not a strict $4$-colouring.

\paragraph{Method A: propagation from two assigned vertices.}
For each block $\{x,y,z\}$, if $D_y=\{a\}$ and $D_z=\{b\}$, replace $D_x$ by
\[
 D_x\leftarrow
 \begin{cases}
    D_x\setminus\{a\},& a=b,\\
    D_x\cap\{a,b\},& a\ne b.
 \end{cases}
\]
Apply the same rule to all three choices of the target vertex in each block. The first case forbids a monochromatic block; the second forbids a rainbow block. Thus no admissible completion is ever discarded by this propagation.

\paragraph{Method B: generalized arc consistency.}
For a block $\{x,y,z\}$, enumerate the local assignments
\[
 R_{xyz}=\{(a,b,c)\in D_x\times D_y\times D_z:
              |\{a,b,c\}|=2\}.
\]
Replace the three domains by the corresponding coordinate projections of $R_{xyz}$. If $R_{xyz}$ is empty, discard the branch. A globally admissible completion must belong to each such local relation, so this stronger propagation rule also never discards an admissible completion.

Both methods are complete: propagation preserves every feasible completion, while branching partitions all remaining assignments according to the value at the selected vertex. Each branch fixes at least one additional variable; consequently the search terminates. The initial three cases exhaust all possibilities up to colour renaming, and the final leaf test distinguishes strict $4$-colourings from colourings using fewer colours.

\begin{table}[htbp]
\centering
\caption{Exhaustive checks of Graham's system. A search node is one invocation of the recursive procedure, including rejected nodes. The leaf counts refer to normalized labelled colourings, not equivalence classes.}
\label{tab:grahamcheck}
\small
\begin{tabular}{c|rr|rr|rr}
 &\multicolumn{2}{c|}{Search nodes}
 &\multicolumn{2}{c|}{3-colour leaves}
 &\multicolumn{2}{c}{4-colour leaves}\\
$s$ & A & B & A & B & A & B\\
\hline
$0$ & 324 & 266 & 2 & 2 & 0 & 0\\
$1$ & 302 & 254 & 0 & 0 & 0 & 0\\
$2$ & 310 & 254 & 0 & 0 & 0 & 0\\
\hline
Total & 936 & 774 & 2 & 2 & 0 & 0
\end{tabular}
\end{table}

The results are presented in Table~\ref{tab:grahamcheck}. Both procedures exclude all strict $4$-colourings. The accompanying Python file \texttt{graham\_sts39\_verification.py} includes the original block data with attribution, verifies the design and both displayed colourings, and runs the two searches without a SAT solver or external Python packages. It reproduces the counts in the table. This constitutes a computational confirmation separate from Graham's original DRAT certificate, which has not been replayed in preparing this revision.

By Theorem~3.7 of~\cite{feasible}, any admissible colouring of an $\STS(39)$ uses $3$, $4$ or $5$ colours. The above checks therefore establish that Graham's system has
\begin{equation}\label{eq:graham}
 \boxed{\Omega(S_{39})=\{3,5\},\qquad r_4(S_{39})=0.}
\end{equation}
The lower and upper chromatic numbers are $3$ and $5$, respectively. The general gap-free conjecture is thus false, although the counterexample is outside the recursively doubled class.

\subsection{A structural restriction at order 39}
\paragraph{Minimum order.}
The order $39$ is also the smallest order of a VTS with a broken spectrum. Indeed, for $7\leq v<31$ the known lower bound of $3$ and the logarithmic upper bound~\cite{milazzobound,feasible} imply that only $3$ and $4$ can be feasible, so no gap is possible. The trivial orders $1$ and $3$ also cannot have a gap. Theorem 3.1 of~\cite{feasible} excludes a single $\STS(31)$ with feasible set $\{3,5\}$; Theorems 3.5 and 3.6 of the same paper restrict the feasible counts at orders $33$ and $37$ to $\{4\}$ and $\{3,4\}$, respectively. These exhaust the admissible orders below $39$. Equation~\eqref{eq:graham} completes the argument.

Since $39$ is not of the form $2^h-1$, Graham's counterexample does not contradict Theorem~\ref{thm:recursive}. A stronger structural statement follows from the preservation theorem.

\begin{corollary}\label{cor:39}
A bicolourable $\STS(39)$ with a broken spectrum contains no $\STS(19)$ subsystem.
\end{corollary}
\begin{proof}
Any such subsystem is bicolourable by restriction, and its feasible set is one of $\{3\}$, $\{4\}$ or $\{3,4\}$ by Theorem 3.2 of~\cite{feasible}. Lemma~\ref{lem:subsystem} and Theorem~\ref{thm:preserve} would imply a gap-free spectrum for the full system, a contradiction.
\end{proof}
In particular, Graham's system $S_{39}$ cannot contain an $\STS(19)$ subsystem. The statement of Corollary~\ref{cor:39} and its combinatorial proof are independent of the computational example.

\subsection{Conclusions and further questions}
The two long-standing conjectures recalled in the Introduction have now been resolved negatively, but by constructions of quite different types. Caleshu~\cite{caleshu} disproves the equality of chromatic numbers in the recursively doubled class; our results then imply that the difference can be arbitrarily large even in this class, while all its spectra remain gap-free. Graham~\cite{graham} disproves the gap-free conjecture for general VTSs, as independently confirmed in Section~7.1.

The problem is now to characterize the VTSs with gap-free spectra, the VTSs with broken spectra, and constructions preserving or eliminating gaps. Further questions concern doublings that preserve the lower chromatic number, the conditions under which the feasible-set sumset inclusion is an equality, and whether direct products of gap-free systems are always gap-free. The sharp growth of $D(v)$ and the optimal logarithmic bounds for $D_{\rm rec}(2^h-1)$ also remain of interest. In particular, finding further examples with broken spectra at larger orders and a purely combinatorial proof for the absence of a strict $4$-colouring in Graham's system are natural questions.

\section*{Acknowledgments}
The authors acknowledge Andrew Caleshu's research note~\cite{caleshu}, which supplies the equality counterexample used in Section 6. The authors acknowledge Peter Graham's construction of the order-$39$ example~\cite{graham}. The authors thank ChatGPT (OpenAI) for its assistance in the preparation of this paper. ChatGPT was used in mathematical discussions, in suggesting constructions and developing drafts of the proofs, in locating relevant literature, and in drafting, revising and typesetting the manuscript in \LaTeX, and in implementing and executing the independent verification algorithms in Section 7. Responsibility for the mathematical results, proofs, bibliographic accuracy and final manuscript rests with the authors.

\section*{Data availability statement}
No empirical datasets are required for this paper. The explicit allocation matrix needed from~\cite{caleshu} is included in Section 6, and the computational minimality claim in that note is not used in the proofs of our structural results. For Section 7, the complete, self-contained Python verification program \texttt{graham\_sts39\_verification.py}, including the block data from Graham's preprint~\cite{graham}, is supplied as supplementary material. It uses only the Python standard library.



\begin{thebibliography}{21}
\bibitem{axenovich2016} M. Axenovich, E. Cherubini and T. Ueckerdt, Spectrum of mixed bi-uniform hypergraphs, \emph{Graphs Combin.} \textbf{32} (2016), 453--461. \href{https://doi.org/10.1007/s00373-015-1586-6}{doi:10.1007/s00373-015-1586-6}.
\bibitem{bujtas} C. Bujtás, M. Gionfriddo, E. Guardo, L. Milazzo, Zs. Tuza and V. Voloshin, Extended bicolorings of Steiner triple systems of order $2^h-1$, \emph{Taiwanese J. Math.} \textbf{21} (2017), 1265--1276. \href{https://doi.org/10.11650/tjm/8042}{doi:10.11650/tjm/8042}.
\bibitem{bujtas2008} C. Bujtás and Zs. Tuza, Uniform mixed hypergraphs: the possible numbers of colors, \emph{Graphs Combin.} \textbf{24} (2008), 1--12. \href{https://doi.org/10.1007/s00373-007-0765-5}{doi:10.1007/s00373-007-0765-5}.
\bibitem{buratti} M. Buratti, M. Gionfriddo, L. Milazzo and V. Voloshin, Lower and upper chromatic numbers for BSTSs($2^h-1$), \emph{Comput. Sci. J. Moldova} \textbf{9} (2001), 259--272.
\bibitem{caleshu} A. Caleshu, Counterexamples to chromatic-number equality in recursively doubled Voloshin triple systems, unpublished AI-assisted research note, 21 December 2026, 4 pp.
\bibitem{cdr} C. J. Colbourn, J. H. Dinitz and A. Rosa, Bicoloring Steiner triple systems, \emph{Electron. J. Combin.} \textbf{6} (1999), \#R25. \href{https://doi.org/10.37236/1457}{doi:10.37236/1457}.
\bibitem{dinitzstinson} J. H. Dinitz and D. R. Stinson, A singular direct product for bicolorable Steiner triple systems, in K. T. Arasu and A. Seress (eds.), \emph{Codes and Designs}, de Gruyter, Berlin, 2002, 87--98. \href{https://doi.org/10.1515/9783110198119.87}{doi:10.1515/9783110198119.87}.
\bibitem{gion2003} M. Gionfriddo, Colourings of hypergraphs and mixed hypergraphs, \emph{Rend. Sem. Mat. Messina}, Ser. II, Tomo XXV, no. 9 (2003), 87--98.
\bibitem{gion2026} M. Gionfriddo, Some problems and conjectures about Voloshin triple systems, \emph{Mathematics} \textbf{14} (2026), Article 42. \href{https://doi.org/10.3390/math14010042}{doi:10.3390/math14010042}.
\bibitem{extending} M. Gionfriddo, E. Guardo and L. Milazzo, Extending bicolorings for Steiner triple systems, \emph{Appl. Anal. Discrete Math.} \textbf{7} (2013), 225--234. \href{https://doi.org/10.2298/AADM130827019G}{doi:10.2298/AADM130827019G}.
\bibitem{feasible} M. Gionfriddo, E. Guardo, L. Milazzo and V. I. Voloshin, Feasible sets of small bicolorable STSs, \emph{Australas. J. Combin.} \textbf{59} (2014), 107--119.
\bibitem{gmvbook} M. Gionfriddo, L. Milazzo and V. I. Voloshin, \emph{Hypergraphs and Designs}, Nova Science Publishers, New York, 2015. ISBN 978-1-63321-911-3.
\bibitem{graham} P. Graham, A Steiner triple system with a broken chromatic spectrum, Hexagon preprint 2611.00873v1 (November 2026), \url{https://hexagonmath.org/2611.00873v1}. Associated data and checks: \href{https://doi.org/10.5281/zenodo.23838455}{doi:10.5281/zenodo.23838455}.
\bibitem{jiang2002} T. Jiang, D. Mubayi, Zs. Tuza, V. I. Voloshin and D. B. West, The chromatic spectrum of mixed hypergraphs, \emph{Graphs Combin.} \textbf{18} (2002), 309--318. \href{https://doi.org/10.1007/s003730200023}{doi:10.1007/s003730200023}.
\bibitem{lofaro} G. Lo Faro, L. Milazzo and A. Tripodi, The first BSTS with different upper and lower chromatic numbers, \emph{Australas. J. Combin.} \textbf{22} (2000), 123--133.
\bibitem{milazzobound} L. Milazzo and Zs. Tuza, Upper chromatic number of Steiner triple and quadruple systems, \emph{Discrete Math.} \textbf{174} (1997), 247--259. \href{https://doi.org/10.1016/S0012-365X(97)80332-9}{doi:10.1016/S0012-365X(97)80332-9}.
\bibitem{milazzo} L. Milazzo and Zs. Tuza, Strict colourings for classes of Steiner triple systems, \emph{Discrete Math.} \textbf{182} (1998), 233--243.
\bibitem{survey} L. Milazzo, Zs. Tuza and V. Voloshin, Strict colorings of Steiner triple and quadruple systems: a survey, \emph{Discrete Math.} \textbf{261} (2003), 399--411.
\bibitem{voloshin} V. I. Voloshin, \emph{Coloring Mixed Hypergraphs: Theory, Algorithms, Applications}, Fields Institute Monographs, Vol. 17, American Mathematical Society, Providence, RI, 2002.
\bibitem{zhao2016} P. Zhao, K. Diao and F. Lu, More result on the smallest one-realization of a given set, \emph{Graphs Combin.} \textbf{32} (2016), 835--850. \href{https://doi.org/10.1007/s00373-015-1603-9}{doi:10.1007/s00373-015-1603-9}.
\bibitem{zhao2018} P. Zhao, F. Lu, V. I. Voloshin and K. Diao, On the structure of uniform one-realizations of a given set, \emph{Graphs Combin.} \textbf{34} (2018), 129--138. \href{https://doi.org/10.1007/s00373-017-1866-4}{doi:10.1007/s00373-017-1866-4}.
\end{thebibliography}
\end{document}